\documentclass[11pt,reqno,a4paper]{amsart}
\usepackage[T1]{fontenc}
\usepackage{lmodern,amsmath,amssymb,amsthm}
\usepackage[a4paper,textwidth=155mm,textheight=233mm,centering,headsep=7mm]{geometry}
\usepackage{xcolor}
\definecolor{ink}{HTML}{104D62}
\usepackage[colorlinks=true,linkcolor=ink,citecolor=ink,urlcolor=ink,
  pdfdisplaydoctitle=true,bookmarksnumbered=true]{hyperref}
\hypersetup{pdftitle={Degrees and intersections of CM elliptic period fields over the field of Gamma values},
 pdfauthor={Ziqian Wang},
 pdfkeywords={CM elliptic curves, Chowla-Selberg formula, Gamma values, ordinary distributions}}
\newtheorem{mainthm}{Theorem}

\newtheorem{thm}{Theorem}[section]
\newtheorem{lem}[thm]{Lemma}
\newtheorem{prop}[thm]{Proposition}
\newtheorem{cor}[thm]{Corollary}
\theoremstyle{definition}
\newtheorem{ex}[thm]{Example}
\newtheorem{rem}[thm]{Remark}
\numberwithin{equation}{section}
\newcommand{\Q}{\mathbb Q}
\newcommand{\C}{\mathbb C}
\newcommand{\Z}{\mathbb Z}
\newcommand{\F}{\mathbb F_2}
\newcommand{\B}{\mathcal G}
\newcommand{\one}{\mathbf 1}
\newcommand{\cl}[1]{\overline{#1}}

\newcommand{\trdeg}{\operatorname{trdeg}}

\newcommand{\smod}{\mathrel{\sim_k}}
\newcommand{\leg}[2]{\left(\frac{#1}{#2}\right)}
\newcommand{\arxivref}[1]{\href{https://arxiv.org/abs/#1}{arXiv:#1}}
\newcommand{\oaifile}[2]{\href{https://github.com/openai/math/blob/d8a83e95f2784780115951f4e26343f0de305676/lean/OAI/NumberTheory/Transcendence/#1}{#2}}
\allowdisplaybreaks[1]
\title[CM elliptic periods over the Gamma field]{Degrees and intersections of CM elliptic period fields\\ over the field of Gamma values}
\author{Ziqian Wang}
\thanks{Xiamen University. \quad ORCID \href{https://orcid.org/0009-0008-0082-2502}{0009-0008-0082-2502}.}
\thanks{\textit{Email.} \href{mailto:37520232205033@stu.xmu.edu.cn}{\texttt{37520232205033@stu.xmu.edu.cn}}.}
\date{December 19, 2026}

\begin{document}
\begin{abstract}
Let $\mathcal G$ be the field generated over the algebraic numbers by
the values of the Gamma function at positive rational arguments.
We compute the joint degree over $\mathcal G$ of any finite family
of nonzero holomorphic elliptic periods with distinct imaginary
quadratic CM fields, taking the full-denominator Gamma rank formula
as a transcendence input. The degree is the product of the class
numbers $h(D)$ divided individually by $\gcd(h(D),2^{\omega(|D|)})$,
times $2^\rho$. Here $\omega$ counts distinct prime factors and
$\rho$ is the rank of explicit classes in the sign cohomology of
the universal ordinary distribution. For two distinct
CM fields the intersection has degree at most two. We exhibit an
infinite family attaining this bound and arbitrarily large families
of pairwise linearly disjoint extensions whose joint degree is smaller
than the product of their degrees by an unbounded power of two.
The integral calculation and the resulting Gamma product identities
are independent of the transcendence input.
\end{abstract}
\maketitle

\section{Introduction}\label{sec:intro}
Put $k=\overline{\Q}\subset\C$ and
\[
       \B=k\bigl(\Gamma(x):x\in\Q,\ 0<x<1\bigr).
\]
For a negative fundamental discriminant $D$, let $\Omega_D$ be a
nonzero period of an invariant differential defined over $k$ on an
elliptic curve over $k$ with complex multiplication by an order in
$\Q(\sqrt D)$. The class of $\Omega_D$ in $\C^\times/k^\times$ is
well defined. Indeed the rational homology has dimension one over
the CM field, the space of invariant differentials has dimension one
over $k$, and all such curves are isogenous over $k$.
Write $K_D=\B(\Omega_D)$ and let $h_D=h(D)$ be the class number
of the maximal order of $\Q(\sqrt D)$, regardless of the order
acting on the curve.

The Chowla--Selberg formula makes $K_D/\B$ a finite cyclic extension.
It gives a power of $\Omega_D$ in $\B$. Determining the least such
power requires allowing \emph{all} rational Gamma arguments in the
base field. Even the individual degrees leave open the question of
which radicals are shared. Under the rank formula below, the periods for $-644$ and
$-1288$ give extensions of degrees four and two with compositum of
degree four. For $-264,-1716,-3432$ each extension has degree two,
any two have compositum of degree four, and all three together still
give degree four.

\subsection{Transcendence input}
The only transcendence result we use is the following fixed-level
rank formula for every $m>2$:
\begin{equation*}\tag{R}\label{rank}
  \trdeg_k k\bigl(\pi,\Gamma(a/m):1\leq a<m\bigr)
                       =1+\varphi(m)/2 .
\end{equation*}
We state explicitly which conclusions use \eqref{rank}. It follows
from the CM and Gamma label results of OpenAI \cite{OAI}, as used
by Xiang \cite[Input 3.1, Theorem 1.1 and Proposition 5.5]{Xiang}.
We detail the implication in Section~\ref{sec:periods}. Another route
is \cite[Theorem 1.2]{Wang} under the period orbit theorem of
\cite{Mon}. We take these external results as inputs. In particular,
the present paper gives no new proof of \eqref{rank}.

\subsection{A formula for arbitrary finite families}
For $m\geq1$, let $U_m$ be the universal ordinary distribution of
level $m$ on $\Q/\Z$, with generators $[x]$ and distribution
relations as in \eqref{dist}. Let $c[x]=[-x]$ and put
\[
  H_m=\ker(1+c:U_m\to U_m)/(1-c)U_m .
\]
This is a vector space over $\F$. For $D=-d<0$ fundamental let
$\chi_D$ be the primitive quadratic character of conductor $d$.
Set $t_D=\omega(d)$, the number of distinct prime divisors, and define, initially in $U_d\otimes\Q$ for the first expression,
\begin{equation}\label{data}
 z_D=2^{-t_D}\sum_{a\in(\Z/d\Z)^\times}\chi_D(a)[a/d],
 \qquad
 a_D=\frac{h_D}{\gcd(h_D,2^{t_D})},\quad
 b_D=\frac{2^{t_D}}{\gcd(h_D,2^{t_D})}.
\end{equation}
We prove that $z_D$ belongs to $U_d$ and that the $z_D$ are jointly
primitive at every common level. Write $\eta_D=b_D\cl{z_D}\in H_m$
when $d\mid m$. The bar denotes the class in sign cohomology.

\begin{mainthm}[Joint degrees and intersections]\label{A}
Assume \eqref{rank}. For a finite set $I$ of distinct negative
fundamental discriminants less than $-4$, take $m$ divisible by all
$|D|$ in $I$. Write $V_I=\langle\eta_D:D\in I\rangle_{\F}$
and $K_I=\B(\Omega_D:D\in I)$. Then
\begin{equation}\label{joint}
              [K_I:\B]=2^{\dim V_I}\prod_{D\in I}a_D .
\end{equation}
For integers $n_D$, one has
\begin{equation}\label{relation}
 \prod_{D\in I}\Omega_D^{n_D}\in\B
 \ \Longleftrightarrow\
 a_D\mid n_D\ \text{for every }D,\quad
 \sum_{D\in I}(n_D/a_D)\eta_D=0 .
\end{equation}
For disjoint $I,J$ use a common level for both. Then $K_I\cap K_J$
is multiquadratic of degree $2^{\dim(V_I\cap V_J)}$. A basis of
$V_I\cap V_J$ gives generators by writing each basis element as
$\sum_{D\in I}e_D\eta_D$, $e_D\in\{0,1\}$, and taking
$\prod_{D\in I}\Omega_D^{e_D a_D}$.
\end{mainthm}

The cases $D=-3,-4$ contribute no extension. Under \eqref{rank},
for $D<-4$ the individual
degree equals $a_D$ or $2a_D$. If $d$ has just one prime factor it is
$h_D$. If $d$ has exactly two prime factors it is $h_D/\gcd(h_D,4)$.
In both cases the extension is linearly disjoint from every compositum
formed using other discriminants. In general the intersection for two
distinct discriminants has degree at most two.

\subsection{Families with common radicals}
The next two theorems describe two different ways in which the
product of the individual degrees can fail to be the joint degree.

\begin{mainthm}[Common quadratic fields]\label{B}
Assume \eqref{rank}. Let $n$ be a product of $s\geq2$ distinct
primes congruent to $7\bmod 8$, with $s$ even. Set $D_j=-jn$ and
$h_j=h_{D_j}$ for $j=4,8$. Then $2^{s+1}\mid h_j$ and
\[
 [K_{D_j}:\B]=h_j/2^s,\qquad
 K_{D_4}\cap K_{D_8}
   =\B(\Omega_{D_4}^{h_4/2^{s+1}})
   =\B(\Omega_{D_8}^{h_8/2^{s+1}}).
\]
This common field has degree two over $\B$. As $n$ varies, these
quadratic fields are jointly linearly disjoint, even when the $n$
have prime factors in common.
\end{mainthm}

\begin{mainthm}[Relations invisible in pairs]\label{C}
Assume \eqref{rank}. Fix distinct primes $p,q\equiv3\bmod8$ with
$\leg{q}{p}=-1$. Choose any $k_0\geq1$ distinct primes $r$ satisfying
\begin{equation}\label{pr}
     r\equiv5\bmod8,\qquad \leg{r}{p}=1,\qquad \leg{r}{q}=-1.
\end{equation}
Let $I$ consist of $D_0=-8pq$ and the two discriminants
$D_r=-4pqr$, $D'_r=-8pqr$ for each chosen $r$. The $2k_0+1$
extensions $K_D/\B$ are pairwise linearly disjoint, but
\[
       [K_I:\B]=2^{-k_0}\prod_{D\in I}[K_D:\B].
\]
Precisely $k_0$ independent binary relations occur, one on each
triple $D_0,D_r,D'_r$. For example one can take $p=3$, $q=11$ and
any distinct primes $r\equiv13\bmod264$.
\end{mainthm}

The Chinese remainder theorem and Dirichlet's theorem supply the
primes in both families. We also give explicit Gamma products for
the common radical in the two-prime case of Theorem~\ref{B} and
for all the triples in Theorem~\ref{C}. These identities hold up
to factors in $k^\times$ without \eqref{rank}.

\subsection{Method}
Divide each Gamma value by $\sqrt{\pi}$ and pass to multiplicative
classes modulo $k^\times$. In the rational negative eigenspace of
the distribution, the centered elliptic period then corresponds to
$C_D/h_D$, where $C_D=2^{t_D}z_D$. The subgroup coming from integral
Gamma products is $(1-c)U_m$. Two questions remain. First, when is
a sum of these vectors integral? The exact divisibility of $C_D$
by $2^{t_D}$ must be tested simultaneously, even at overlapping
conductors. Second, when is an integral anti-invariant a difference
$y-cy$? This question lives in $H_m$. The two families exploit
respectively equality of two nonzero classes and a relation among
three distinct nonzero classes.

\subsection{Relation to earlier work}
The theory of ordinary distributions is due to Kubert
\cite{K1,K2}. Anderson \cite{And} gives a homological approach
to the sign action. Xiang \cite[Theorem 6.1]{Xiang} obtains a
compatible integral basis for the centered Gamma columns. In particular
one can also deduce fixed-level descent of those columns from that
theorem. We use Kubert's description because we need to compare
individual cohomology classes at different supports.

For comparison, Schmid \cite{Sch} studies the Stickelberger element
in the group ring of an imaginary quadratic field. Our computation
takes place after passing to the full cyclotomic level. For work on
algebraic Gamma monomials and almost abelian extensions of $\Q$,
see Anderson \cite{Das}. The algebraic factors in those monomials
are already in $\B$.
Kahn and Otsubo \cite[Section 4.2]{KO} study integral multiples of
CM types generated by Jacobi types, using Stickelberger ideals.
Zhang and Yang \cite[Theorems 1.1 and 1.2]{ZY} and Stander \cite{Sta}
study Gamma values in relation to ordinary periods. Here we start
with the field of \emph{all} Gamma values and adjoin specified elliptic
periods. The problem is to compute the orders and relations of the
corresponding quadratic characters in an integral quotient. The
rational rank formula and the abstract criterion for membership
of a monomial in a monomial field are previous results
\cite{OAI,Xiang,Wang,Goel}. Our calculation
uses the simultaneous primitivity in Lemma~\ref{primitive} and
the evaluation of the residual classes in Sections~\ref{sec:pairs}
and~\ref{sec:triples}.

\section{Integral distributions and their sign classes}\label{sec:dist}

\subsection{Levels and supports}
Let $A_m=m^{-1}\Z/\Z$ and $G_m=(\Z/m\Z)^\times$.
The group $U_m$ is generated over $\Z$ by $[x]$, $x\in A_m$,
including $[0]$, subject to
\begin{equation}\label{dist}
           [x]=\sum_{\substack{y\in A_m\\ ly=x}}[y]
        \qquad(l\mid m\text{ prime},\ x\in A_{m/l}).
\end{equation}
Relations for composite divisors follow by iteration.
For $m\mid M$ the symbol maps give $U_m\to U_M$.
Units act by $u[x]=[ux]$ for $u\in G_m$.
Write $U_m^-=\ker(1+c)$, $U_m^\Q=U_m\otimes\Q$ and
$(U_m^\Q)^-=U_m^-\otimes\Q$.
Since $2v=(1-c)v$ for $v\in U_m^-$, the group $H_m$ is killed by two.

We record the facts about these groups used below. We call a
positive integer admissible if it is odd or divisible by four.
For a set $S$ of primes let $m(S)$ be the product of its odd
members, multiplied by four if $2\in S$.

\begin{prop}[Kubert]\label{kub}
\leavevmode
\begin{enumerate}
\item $U_m$ is free of rank $\varphi(m)$, and $U_m^\Q$ is the rational
regular representation of $G_m$. The maps $U_m\to U_M$ for $m\mid M$
are saturated injections.
\item If $m$ is admissible, $H_m\to H_M$ is injective for every
multiple $M$. It is an isomorphism when $M$ is admissible and has
the same prime support as $m$.
\item For a finite set $S$ of primes, $H_{m(S)}$ has a basis
indexed by the odd-cardinality subsets of $S$. One can choose it
so that for every $T\subseteq S$ the image of $H_{m(T)}$ is the
span of the basis vectors indexed by subsets of $T$.
\end{enumerate}
\end{prop}
\begin{proof}
For the rank and the rational model see \cite[Theorem 1.8]{K1} and
\cite[Section 1]{K2}. The sign-cohomology results are
\cite[Propositions 3.2, 3.3, 3.9 and Theorem 4.2]{K2}, also developed in
\cite[Section 5.3]{And}. More explicitly, at $m(S)$ choose, at each
level $m(T)$ with $|T|$ odd, a lift of the generator of the
sign cohomology of the quotient by the proper support levels.
Kubert's Theorem 4.2 says that their images form a basis.
The same choices work in every sublevel, giving (3).
Changing exponents while keeping admissible levels and the same
prime support induces isomorphisms by Proposition 3.3 of \cite{K2}.
Together these give (2) for admissible targets. For other targets
factor the map into the next level $2M$, which is admissible.

For clarity we give a nested basis argument for saturation in
(1), cf.\ \cite[Section 5.3]{And}. In each primary component keep zero. For each $l^j$, $j\geq1$,
within the points of exact order $l^j$ remove one point from every
nonempty fiber of multiplication by $l$. Make the choices once for
all levels. Keep a global symbol if every component is kept.
For a removed component $z$ and the sum $y$ of the others, use
\[
          [z+y]=[lz+ly]-\sum_{z'\ne z,\ lz'=lz}[z'+y]
\]
where $z'$ ranges over the $l$-primary component. The right side
has smaller order or the same order with fewer removed components.
This proves generation by induction. The number kept at $l^e$ is
$1+\sum_{j=1}^e(\varphi(l^j)-\varphi(l^{j-1}))=\varphi(l^e)$.
The rank assertion makes the resulting symbols a basis. The bases
are nested and their common symbols at two levels are precisely
those of the greatest common divisor.
\end{proof}

\begin{cor}[Descent]\label{desc}
For admissible $m$ and any multiple $M$, inside $U_M^\Q$ one has
\[
           (1-c)U_M\cap U_m^\Q=(1-c)U_m.
\]
\end{cor}
\begin{proof}
An element on the left is integral at level $m$ by saturation.
It is anti-invariant, and its class in $H_m$ dies in $H_M$.
Apply Proposition~\ref{kub}(2).
\end{proof}

\subsection{Primitive character sums}
Use $D=-d$ fundamental, allowing $-3,-4$ in the distribution
calculations. Factor $d=\prod_{i\in S}q_i$ into exact prime powers
$q_i=l_i^{e_i}$. The local factors $\chi_i$ of $\chi_D$ are
primitive quadratic characters. For $\varnothing\ne T\subseteq S$
write $d_T=\prod_{i\in T}q_i$, $\chi_T=\prod_{i\in T}\chi_i$, and
\[
        C_T=\sum_{a\in G_{d_T}}\chi_T(a)[a/d_T],
        \qquad z_T=2^{-|T|}C_T .
\]
We use $C_D:=C_S$, so $z_S=z_D$. We also use $z_T$ for even
characters. The parity specifies $cz_T=\chi_T(-1)z_T$.

\begin{lem}[Integral content and simultaneous primitivity]\label{primitive}
All the $z_T$ are integral. For distinct negative fundamental
discriminants $D_j=-d_j$ dividing a common level in absolute value,
\[
   \sum_j x_j z_{D_j}\in U_M,\quad x_j\in\Q,\quad d_j\mid M
                \quad\Longrightarrow\quad x_j\in\Z\text{ for all }j .
\]
\end{lem}
\begin{proof}
We first prove the identity
\begin{equation}\label{positive}
 \sum_{a\in G_d}\prod_{i\in S}(1+\chi_i(a))[a/d]
  =\sum_{\varnothing\ne T\subseteq S}
       \prod_{i\notin T}(1-\chi_T(l_i))\, C_T .
\end{equation}
Expand the left side. For the term indexed by $T$, first allow all
lifts of each unit modulo $d_T$. Their distribution sum gives $C_T$.
To exclude multiples of primes outside $T$, use inclusion--exclusion.
For a product $b$ of distinct excluded primes the substitution $a=ba'$
and distribution from level $d/b$ give the contribution
$\chi_T(b)C_T$ before its inclusion--exclusion sign.
The empty term is zero since the sum of all symbols of exact order
$d>1$ vanishes. Indeed the sum over $A_j$ equals $[0]$ for each
$j\mid d$, and one can invert over divisors. This proves
\eqref{positive}. Its left side is divisible by $2^{|S|}$.
Every missing index on the right contributes zero or two, so
induction on $|S|$ gives the asserted integrality. Here the
induction applies to every nonempty subcollection of the primitive
local factors, with no parity restriction. The argument for one
factor starts with the empty term equal to zero.

For every $i$ choose units $u_i,v_i$ modulo $q_i$ congruent modulo
$q_i/l_i$ on which $\chi_i$ has opposite signs. Such a pair exists
by primitivity. Define an integral functional using exact order $d$ by
\begin{equation}\label{func}
 L_d([a/d])=\prod_{i\in S}
    (\one_{a\equiv u_i\bmod q_i}-\one_{a\equiv v_i\bmod q_i}),
      \qquad a\in G_d ,
\end{equation}
and give it value zero on all other symbols. In each relation
\eqref{dist} the two possible nonzero terms above a lower order
cancel. The Chinese remainder theorem gives $L_d(C_D)=\pm 2^{|S|}$,
so $L_d(z_D)=\pm1$.

Extend $L_d$ to $U_M$ by zero on the complementary nested basis.
It annihilates $U_{d'}$ whenever $d\nmid d'$, because the common
basis symbols lie in $U_{\gcd(d,d')}$. Apply this functional for a
maximal $d_j$ under divisibility, remove the resulting integral
term, and repeat. This also covers a pair of levels with the same
prime support and different exponents at two.
\end{proof}

\begin{rem}\label{test}
The classes used below are computable by binary linear algebra.
For $v\in U_m^-$, the equation $v=(1-c)y$ is solvable over $\Z$
if it is solvable modulo two. Indeed $v-(1-c)y=2z$ implies
$cz=-z$ by torsion-freeness, so $v=(1-c)(y+z)$.
Thus $H_m$ embeds in $U_m/(2U_m+(1-c)U_m)$.
Dividing \eqref{positive} by $2^{|S|}$ expresses $z_D$ integrally
in terms of the sum over simultaneous positive signs and lower $z_T$.
This avoids division by two in the binary computation.
\end{rem}

\section{From distributions to fields}\label{sec:periods}

\subsection{The numerical input}
For clarity we spell out the source of \eqref{rank}. In the notation
of \cite[Input 3.1]{Xiang}, the label of $\pi$ is the constant one
and the label of $\Gamma(a/m)$, $0<a<m$, is
\[
        f_{a,m}(u)=1-\{ua/m\},\qquad u\in G_m ,
\]
where braces denote fractional part. The CM label theorem identifies
the transcendence degree of this list with the rational rank of
its labels. See the declarations
\oaifile{Exponential/Fields/EPSpec.lean\#L97-L104}{\texttt{Labels.trdeg\_eq}}
and
\oaifile{Exponential/Fields/EPSpec.lean\#L177-L181}{\texttt{GammaLabels.gamma}}
in \cite{OAI}, with the instances
\oaifile{Proofs/ExponentialPi.lean\#L155-L159}{\texttt{Labels.assembled}}
and
\oaifile{Proofs/ExponentialIndependence.lean\#L197-L201}{\texttt{GammaLabels.assembled}}.
For the residue formula see also
\oaifile{Exponential/Fields/Gamma.lean\#L431-L432}{\texttt{gammaLabel\_nat\_div}}.
All unit residues occur by cyclotomic Galois theory.

Indeed $f_{a,m}(u)+f_{a,m}(-u)=1$. For each odd character of $G_m$
with primitive inducing character $\psi$ of conductor $e\mid m$,
the pairing of $f_{m/e,m}$ with the character is a nonzero multiple of
\[
         -\frac1e\sum_{a\in G_e}a\psi(a)=L(0,\psi)\ne0 ,
\]
using least positive representatives. Nonvanishing follows from the
Dirichlet functional equation and nonvanishing at one. Translates of
$f_{m/e,m}$ are also among the columns. Character projection therefore
gives all odd functions over $\C$, and the rank descends to $\Q$.
There are $\varphi(m)/2$ odd characters for $m>2$. This proves
\eqref{rank} from the stated input. In what follows we use just
\eqref{rank}, with no comparison assertion for general motives.

\subsection{Centered Gamma products}
Write $x\smod y$ if $x/y\in k^\times$. When one side denotes a
class, we mean equality in $\C^\times/k^\times$. In Gamma arguments
and numerical sums we represent units by least positive integers.
The quotient
$\C^\times/k^\times$ is uniquely divisible. For $0<x<1$ rational put
$g(x)=\Gamma(x)/\sqrt{\pi}$ and put $g(0)=1$. Use fractional parts
to make this a function on $\Q/\Z$.

\begin{lem}\label{center}
The assignment $[x]\mapsto g(x)\bmod k^\times$ induces compatible
homomorphisms $g_m:U_m^\Q\to\C^\times/k^\times$ which are trivial
on the $c$-invariants. Put $P_m(v)=g_m(v/2)$ for
$v\in (U_m^\Q)^-$. Then $P_m((1-c)y)=g_m(y)$.
Assuming \eqref{rank}, any representatives of distinct pairs
\[
            (u,v)\in\Q\oplus (U_m^\Q)^-
       \quad\longmapsto\quad (\sqrt{\pi})^uP_m(v)
                   \pmod{k^\times}
\]
are linearly independent over $k$, for $m>2$.
\end{lem}
\begin{proof}
For $0<x<1$, Gauss multiplication gives
$\prod_{j=0}^{l-1}g((x+j)/l)=2^{(l-1)/2}l^{1/2-x}g(x)$.
At $x=0$ use reflection in pairs and $g(1/2)=1$.
Thus \eqref{dist} holds modulo $k^\times$. Reflection also gives
$g_m(cy)=g_m(y)^{-1}$, proving the first statements.

The source of the displayed map has dimension $1+\varphi(m)/2$
by Proposition~\ref{kub}. Choose a rational basis and representatives
of its images. All level-$m$ Gamma values and $\pi$ are algebraic
over the field of these representatives, since each is a rational
power product up to an algebraic scalar. By \eqref{rank} the basis
representatives must be algebraically independent. For finitely many
pairs, take common roots of the basis representatives to clear all
exponent denominators. These roots remain algebraically independent.
The pairs give distinct Laurent monomials in them up to factors
in $k^\times$, proving linear independence.
\end{proof}

\begin{lem}[The elliptic vector]\label{ell}
For $D=-d<-4$ and $d\mid m$ one has
\begin{equation}\label{cs}
     \frac{\Omega_D}{\sqrt{\pi}}\smod
       \prod_{a\in G_d}\Gamma(a/d)^{\chi_D(a)/(2h_D)}
       \smod P_m\left(\frac{b_D}{a_D}z_D\right).
\end{equation}
Also $\Omega_{-3},\Omega_{-4}\in\B$.
\end{lem}
\begin{proof}
The first equivalence is the elliptic Chowla--Selberg formula
\cite{CS,Gross,Yang}. In the usual normalization the exponent is
$|\mathcal O_D^\times|\chi_D(a)/(4h_D)$ for the maximal order.
We may pass to that order by isogeny. For $D<-4$ the unit group
has order two. Centering does not change the product because
$\sum_{a\in G_d}\chi_D(a)=0$. Now $C_D/h_D=(b_D/a_D)z_D$.
For $D=-3,-4$ the exponents on the Gamma ratio are respectively
$3/2$ and $1$. At $-3$ the ratio $\Gamma(1/3)/\Gamma(2/3)$ is
$\smod \Gamma(1/3)^2/\pi$ by reflection, and $\sqrt{\pi}=\Gamma(1/2)$.
\end{proof}

\subsection{The monomial criterion over an infinite base}
The next step keeps track of integral exponents as the denominator grows.

\begin{prop}\label{criterion}
Let $m>2$ be admissible and let $v_j\in(U_m^\Q)^-$.
Choose representatives $x_j$ of $P_m(v_j)$.
Assume \eqref{rank}. Representatives belonging to distinct cosets
modulo $(1-c)U_m$ are linearly independent over $\B$.
Moreover $x_j\in\B$ if and only if $v_j\in(1-c)U_m$.
The implication from the vector condition to field membership holds
without \eqref{rank}.
\end{prop}
\begin{proof}
If $v_j=(1-c)y$ for $y\in U_m$, Lemma~\ref{center} expresses
$x_j$ up to $k^\times$ as an integral product of centered Gamma
values. Conversely, consider a proposed linear dependence with
nonzero coefficients in $\B$. Take a common multiple $M$ of $m$ and
all denominators in the coefficients. Clear their rational function
denominators. Write each polynomial coefficient as a sum of terms
represented by $(u,(1-c)y)$, with $u\in\Z$, $y\in U_M$, using
$\Gamma(a/M)=\sqrt{\pi}\,g(a/M)$. Combine equal pairs, absorbing
algebraic factors into the coefficients. Each nonzero coefficient
retains a term. Terms attached to distinct cosets of the $v_j$ cannot coincide,
since a difference in $(1-c)U_M$ would already belong to
$(1-c)U_m$ by Corollary~\ref{desc}. This contradicts
Lemma~\ref{center} at $M$. Include the pair $(0,0)$ to obtain
the converse for membership.
\end{proof}

\begin{proof}[Proof of Theorem~\ref{A}]
The empty family gives the base field. For a nonempty list first
take $m$ to be the least common multiple of the absolute discriminants.
It is admissible and exceeds two. By Proposition~\ref{kub}(2),
passing from it to any multiple preserves the ranks, relations and
intersections of our subspaces. For two lists use the least common
multiple for their union.

Put $v_D=(b_D/a_D)z_D$. By Lemma~\ref{ell}, we can replace each
generator $\Omega_D$ by a representative of $P_m(v_D)$.
For $\sum n_Dv_D$ to lie in $(1-c)U_m$, it must first be integral.
By Lemma~\ref{primitive} and coprimality of $a_D,b_D$, this means
exactly that all $a_D\mid n_D$. The remaining condition is the
vanishing of its class in $H_m$. This proves \eqref{relation} by
Proposition~\ref{criterion}. The index of this relation subgroup in
$\Z^I$ is the product of the divisibility index $\prod a_D$ and
the index $2^{\dim V_I}$ of the binary kernel.

Take one Laurent monomial for each coset. Their $\B$-span is a
finite-dimensional domain containing all generators and closed under
multiplication, hence is the whole field. They are independent by
Proposition~\ref{criterion}, which proves \eqref{joint}. Without
\eqref{rank} the spanning argument still gives the upper bound and
the sufficiency in \eqref{relation}.

All the fields are Galois over $\B$, which contains the roots of
unity, since every generator has a positive integral power in $\B$.
For disjoint sets $I,J$, divide the product of the two degrees
by the degree for $I\cup J$. The result is $2^{\dim(V_I\cap V_J)}$.
The elements given in Theorem~\ref{A} have squares in $\B$, and
two lifts of the same vector from the two sides have quotient in
$\B$ by \eqref{relation}. The squarefree products of the generators
attached to a basis are linearly independent by
Proposition~\ref{criterion}. Thus these generators account for
the entire intersection.
\end{proof}

\begin{cor}\label{single}
Write $\delta_D=1$ if $\cl{z_D}=0$ and $\delta_D=2$ otherwise.
Under \eqref{rank} the individual degree is
\[
       N_D=\frac{\delta_D h_D}{\gcd(\delta_D h_D,2^{t_D})}.
\]
The minimal polynomial is $T^{N_D}-\Omega_D^{N_D}$.
In particular the odd part of any joint degree is the product
of the odd parts of the corresponding class numbers.
\end{cor}
\begin{proof}
In the single-generator case the relation is $a_D\mid n$ and
$\delta_D\mid b_D(n/a_D)$. This gives the stated order. The
binomial belongs to $\B[T]$ and its degree equals the field degree.
The last assertion follows from \eqref{joint}.
\end{proof}

\begin{cor}\label{overlap}
For arbitrary finite lists of distinct discriminants indexed by
sets $I,J$ as in Theorem~\ref{A}, put $L=I\cap J$. Under \eqref{rank},
\[
  [K_I\cap K_J:K_L]=2^{\dim(V_I\cap V_J)-\dim V_L}.
\]
This extension of $K_L$ is generated by the square roots prescribed
in Theorem~\ref{A} for any lifts of a basis of
$(V_I\cap V_J)/V_L$.
\end{cor}
\begin{proof}
Divide the degree product by the degree for $I\cup J$ and then by
the degree for $L$. The indicated elements belong to both fields
by \eqref{relation}, with squares in $\B$. A nonempty squarefree
product of them cannot lie in $K_L$. Indeed the monomials in the
periods from $L$ span $K_L$ over $\B$, and equality of the coset of that product
with one of theirs would put the associated binary combination in
$V_L$ by \eqref{relation}. The same argument separates any two
products over $K_L$ by expanding coefficients in that spanning
set and using Proposition~\ref{criterion}.
\end{proof}

\section{Ramified primes and small supports}\label{sec:small}

\subsection{Two elementary class group observations}
For an odd prime $l\mid d$ define on ideal classes the character
$\nu_l(\mathfrak a)=(N\mathfrak a/l)$, using integral representatives
prime to $l$. It is well defined since a local unit norm at a ramified
odd prime reduces to a square. One may choose representatives coprime
to any prescribed finite set by weak approximation.

\begin{lem}\label{genus}
Let $L=\Q(\sqrt{-u})$ with $u>1$ squarefree and discriminant $D$.
Write $\mathfrak p_l$ for the unique prime above a ramified prime $l$.
\begin{enumerate}
\item The classes of the $\mathfrak p_l$ generate $\mathrm{Cl}(L)[2]$,
and $\prod_{l\mid u}\mathfrak p_l=(\sqrt{-u})$.
\item If $D=-4n$ or $-8n$ with $n$ odd and squarefree,
$n\equiv1\bmod4$, the characters $\nu_l$ for $l\mid n$ give a
surjection onto $\{\pm1\}^{\omega(n)}$.
\end{enumerate}
\end{lem}
\begin{proof}
If a fractional ideal $\mathfrak a$ represents a class fixed by
conjugation then $\overline{\mathfrak a}=(v)\mathfrak a$ with
$v\bar v=1$ by norms. Take $w=1+v$ for $v\ne-1$ and $w=\sqrt{-u}$
otherwise. Then $w/\bar w=v$, so $(w)\mathfrak a$ is stable.
Split pairs and inert factors contribute principal ideals. The
ramified factors have principal squares. Conjugation acts by inversion,
and the displayed relation follows by squaring the two ideals.

For (2), prescribe the Legendre symbols of an odd prime $b$ at all
$l\mid n$. By quadratic reciprocity the remaining factor in
$\chi_D(b)$ is the nontrivial local character of conductor four or
eight. Prescribe $b\bmod 8$ to make $\chi_D(b)=1$. Dirichlet's
theorem supplies such primes in the resulting progression. Either
prime above $b$ has norm $b$ and realizes the requested signs.
\end{proof}

\subsection{Notation for primary components}
We use products of formal sums on \emph{disjoint} primary components
as shorthand for the exterior product followed by addition in $\Q/\Z$.
Thus $[x][y]$ stands for $[x+y]$. Expand these expressions on free
symbols before imposing relations. No ring structure on $U_m$ is
asserted. On components of level coprime to $b$ write
$\sigma_b[x]=[bx]$, and let $T_{l^e}$ be the sum of
the symbols of exact order $l^e$. For a sum $V$ on components away
from $l$, distribution gives
\begin{equation}\label{norm}
       T_{l^e}V=(\sigma_{l^e}-\sigma_{l^{e-1}})V .
\end{equation}
Indeed subtract the sum of shifts by $A_{l^{e-1}}$ from that by
$A_{l^e}$. In particular the right side has no $l$-component.

\begin{prop}\label{two}
If $D<-4$ and $t_D\le2$, then $\eta_D=0$. For $t_D=1$ one has
$h_D$ odd. For $t_D=2$ one has $a_D=h_D/\gcd(h_D,4)$.
Consequently under \eqref{rank} the individual degrees are respectively
$h_D$ and $a_D$, with linear disjointness from every compositum
attached to other discriminants.
\end{prop}
\begin{proof}
For one prime the ramified class is principal by
Lemma~\ref{genus}(1), so $h_D$ is odd and $b_D$ even.
Suppose there are two primes. Exactly one local character is odd.
Write their prime powers as $q_o=p_o^{e_o}$ and $q_e=p_e^{e_e}$,
with local characters $\chi_o,\chi_e$ of odd and even parity.

First suppose $\chi_e(p_o)=-1$. If $p_e$ is odd, $\nu_{p_e}$
takes value $-1$ on $\mathfrak p_{p_o}$. If $p_e=2$ the even
character has conductor eight and $\nu_{p_o}(\mathfrak p_2)
=(2/p_o)=\chi_e(p_o)=-1$. By Lemma~\ref{genus}(1) the two-torsion
has order at most two. The detected class has order two and is not
a square. Hence $4\nmid h_D$ by the structure of finite abelian
groups. Again $b_D$ is even.

Now suppose $\chi_e(p_o)=1$. Then $\chi_o(p_e)=1$ as well.
For odd primes this follows from reciprocity since $p_e\equiv1\bmod4$.
If $p_e=2$, use $(2/p_o)=1$. If $p_o=2$, then $p_e\equiv1\bmod4$
and $(2/p_e)=1$, which covers both odd characters at two.
In particular both cross signs are positive. In \eqref{positive}
the proper terms vanish. In additive primary coordinates $z_D$
is the sum of $[a/q_o+b/q_e]$ for $a\in A$ and $b\in B$, the two
local positive sets. Write $F_b=\sum_{a\in A}[a/q_o+b/q_e]$.
Since $-A$ is the negative set and $-B=B$, \eqref{norm} gives
\[
          F_b+cF_{-b}=[q_o b/q_e]-[(q_o/p_o)b/q_e].
\]
Sum over representatives of $B/\{\pm1\}$ modulo $(1-c)U_d$.
The left side becomes $z_D$ and the right side vanishes since
$p_o$ permutes those pairs. Thus $\cl{z_D}=0$.
The assertions on the fields follow from Theorem~\ref{A}.
\end{proof}

\begin{ex}\label{prime}
For $p>3$ prime, $p\equiv3\bmod4$, put $h=h_{-p}$ and
$R=\{a\in G_p:(a/p)=1\}$. Reflection in \eqref{cs} gives
\[
      \Omega_{-p}^{h}\smod
      \pi^{(h-|R|)/2}\prod_{a\in R}\Gamma(a/p).
\]
The exponent on $\pi$ is integral. For $p=23$ and $31$ both
class numbers are three, so the joint degree is nine under \eqref{rank}.
At $-39$ the class number is four but the period already belongs to
$\B$. In the latter case membership follows from the positive-sign
case of the proof even without \eqref{rank}.
\end{ex}

\section{Common quadratic fields}\label{sec:pairs}

\subsection{Characters at four and eight}
Let $P$ be a nonempty finite set of odd primes, $n=\prod_{l\in P}l$,
and suppose $n\equiv1\bmod4$. For any subset $S\subseteq P$ put
$\lambda_l(a)=(a/l)$, $\lambda_S(a)=\prod_{l\in S}\lambda_l(a)$ and
\begin{equation}\label{Ws}
 W_S(x)=\sum_{a_l\in G_l,\ l\in S}
   \left(\prod_{l\in S}\lambda_l(a_l)\right)
   \left[x+\sum_{l\in S}a_l/l\right],\qquad
 R_S(x)=(1-c)W_S(x).
\end{equation}
Here $x\in A_8$ and $W_\varnothing(x)=[x]$. Set $y=1/8$.
For the full support write $R_j=R_P(jy)$. The quadratic character
$\lambda_P$ is even. Thus $R_P(x)=W_P(x)-W_P(-x)$.
For $j=4,8$ write $\chi_{-j}$ for the character of discriminant $-j$.

\begin{lem}\label{crt}
Let $\kappa_P=\prod_{l\in P}\lambda_l(n/l)$. Then
\begin{align}
 C_{-4n}&=\kappa_P\chi_{-4}(n)\lambda_P(4)\lambda_P(2)(R_1-R_3),
                                                        \label{c4}\\
 C_{-8n}&=\kappa_P\chi_{-8}(n)\lambda_P(8)(R_1+R_3).
                                                        \label{c8}
\end{align}
\end{lem}
\begin{proof}
At level $jn$ the additive coordinates $u/j+\sum_l a_l/l$ have
numerator $nu+\sum_l( jn/l)a_l$.
The factors independent of $u,a_l$ in the character are exactly
$\kappa_P\chi_{-j}(n)\lambda_P(j)$.
The local signs at eight are positive at $1,3$ and negative at $5,7$.
At four the signed sum is $R_P(2y)$. Distribution at two gives
\[
      W_P(2y)=\lambda_P(2)\bigl(W_P(y)+W_P(-3y)\bigr)
\]
by reindexing the odd coordinates. Subtract the conjugate.
\end{proof}

\begin{lem}\label{top}
Suppose all $l\in P$ are $3\bmod4$ and $|P|$ is even.
The two classes $\cl{z_{-4n}}$ and $\cl{z_{-8n}}$ in $H_{8n}$
have nonzero coordinate at the full prime support, identifying
$H_{4n}$ with $H_{8n}$ by Proposition~\ref{kub}.
\end{lem}
\begin{proof}
For $4n$ take the functional \eqref{func} at $1,-1$ on each
component. All local characters are odd. The functional is
anti-invariant and takes value $\pm1$ on $z_{-4n}$.
It annihilates the lower prime supports, and is even on $(1-c)U_{4n}$.
This proves the assertion by Proposition~\ref{kub}(3).

For $8n$ use that same rule at exact order $8n$ with $1,-1$ modulo
eight, and \emph{also} use the original functional at order $4n$.
Set the other values to zero. For distribution from $4n$ to $8n$,
the two numerators lifting $a$ are $a$ and $a+4n$.
The signed test at eight sums to the signed test at four, with all
odd residues unchanged. In the other relations the two possible
nonzero values cancel or all terms vanish. This defines an
anti-invariant functional taking value $\pm1$ on $z_{-8n}$.
It kills the images of all proper prime supports of $4n$ and again
detects the required coordinate.
\end{proof}

\subsection{Equality of the two sign classes}
\begin{lem}\label{difference}
If every $l\in P$ is $1$ or $7\bmod8$ and $n\equiv1\bmod4$, then
$\cl{z_{-4n}}=\cl{z_{-8n}}$ in $H_{8n}$.
\end{lem}
\begin{proof}
Let $s=|P|$, $X=3/8$, $Y=5/8$. By Lemma~\ref{crt} a signed
difference of the two integral $z$'s is
\[
                 \frac{W_P(X)-W_P(Y)}{2^s}.
\]
At exact order eight choose the nested basis of Proposition~\ref{kub}
keeping $X,Y$ and deleting $1/8,7/8$. These are valid choices as
the two retained points belong to different doubling fibers.
Let $J$ be the span of the basis symbols with primary component
at two in $\{X,Y\}$. Reduction of any discarded odd component
preserves this pair, since multiplication by $l$ preserves it.
Consequently $J$ is stable under $c$ and contains $W_P(X),W_P(Y)$.
Being a direct summand as an abelian group, it also contains the
integral signed difference.

Filter $J$ by the number of nonzero odd components of a basis symbol.
The graded piece in degree $j$ is the direct sum, over $|S|=j$,
of the modules
\begin{equation}\label{graded}
 \Z\{X,Y\}\otimes
       \bigotimes_{l\in S}\left(\Z[G_l]/\Z\sum_{a\in G_l}[a]\right)
\end{equation}
with diagonal negation. In fact the relation for the sum of all
nonzero shifts at $l$ has smaller support by \eqref{norm}.
Removing one element at each $l$ gives exactly the bases on both
sides. This proves the identification and the claimed stability
of the filtration.

Each summand of \eqref{graded} is free over $\Z[\langle c\rangle]$.
Pair a basis of the $X$ copy with its conjugate in the $Y$ copy.
Thus every graded piece has zero first cohomology. Successive long
exact sequences give $H^1(\langle c\rangle,J)=0$. The difference
in $J$ is anti-invariant, hence lies in $(1-c)J$. Signs are immaterial
in $H_{8n}$.
\end{proof}

\begin{proof}[Proof of Theorem~\ref{B}]
For $D=-4n,-8n$ the class of $\mathfrak p_2$ belongs to the
kernel of all the characters in Lemma~\ref{genus}(2), since
$(2/l)=1$. It has order two. Indeed the rings of integers have
the norm forms $x^2+ny^2$ and $x^2+2ny^2$, respectively, neither
of which represents two. Surjectivity gives $2^{s+1}\mid h_D$,
so $b_D=1$. By Lemmas~\ref{top} and \ref{difference} both
$\eta$'s are the same nonzero class. Apply Theorem~\ref{A}.

For finitely many different $n$ take a common level four times
the product of the distinct odd primes. The classes for $-4n$
are independent. In any nonempty relation choose a maximal support
under inclusion. Only that term can contribute to its full coordinate,
and it does so by Lemma~\ref{top}. Theorem~\ref{A} now gives degree
$2^j$ for the compositum of any $j$ of the indicated quadratic fields.
\end{proof}

\section{Relations among three or more fields}\label{sec:triples}

\subsection{A distribution identity}
We first give one expansion that will produce both the explicit
two-field formula and the three-field relation. Keep the notation
of \eqref{Ws}. For $l\in P$ let $N_l$ be the nonzero nonsquares
modulo $l$, and let $N_l^+=N_l\cup\{0\}$, $N_l^-=N_l$.
Choose $\epsilon_l\in\{1,-1\}$, with the superscripts $+$ and $-$
identified with $1$ and $-1$. Put
\[
 I_\epsilon=\prod_{l\in P}N_l^{\epsilon_l},\qquad
 E_\epsilon(x)=\sum_{a\in I_\epsilon}
          \left[x+\sum_{l\in P}a_l/l\right].
\]
Let $\mathcal T_b$ act on functions of $x\in A_8$ by replacing
$x$ by $bx$.

\begin{lem}\label{expand}
For $x\in A_8$ one has
\begin{equation}\label{expansion}
  2^{|P|}(1-c)E_\epsilon(x)
  =\sum_{S\subseteq P}(-1)^{|S|}
      \left(\prod_{l\notin S}
        (\epsilon_l+\lambda_S(l)\mathcal T_l)\right)R_S(x).
\end{equation}
At $y=1/8$, put $A=\mathcal T_3$. Then $A^2=1$ and
$\mathcal T_{-1}R_S=-\lambda_S(-1)R_S$. If $\lambda_S$ is odd,
\begin{equation}\label{odd}
      (1+A)R_S(y)=(\lambda_S(8)-\lambda_S(4))W_S(0).
\end{equation}
\end{lem}
\begin{proof}
Twice the local indicator is $1+\epsilon_l\one_0-\lambda_l$.
For a given character support $S$, summing over all shifts at
$l\notin S$ multiplies the other coordinates by $l$ by distribution.
Reindexing the coordinates in $S$ gives $\lambda_S(l)$.
For several unrestricted primes the same computation uses their
product. This proves \eqref{expansion} upon applying $1-c$.
The assertion on negation follows by replacing all $a_l$ by $-a_l$.
In the odd case the left side of \eqref{odd} is
$\sum_{j\in G_8}W_S(j/8)$. Apply \eqref{norm} at eight and reindex.
\end{proof}

\begin{cor}\label{pairformula}
For distinct $p,q\equiv7\bmod8$ order them so that
$(q/p)=-1$. Put $I=N_p^-\times N_q^+$,
$u_j=h_{-jpq}/8$ for $j=4,8$. Then, without \eqref{rank},
\begin{equation}\label{pairidentity}
 \frac{\Omega_{-8pq}^{u_8}}{\Omega_{-4pq}^{u_4}}
 \smod
 \frac{\Gamma(1/2)^{|I|+u_8-u_4}}
      {\displaystyle\prod_{(a,b)\in I}
          \Gamma\left(\left\{3/8+a/p+b/q\right\}\right)}.
\end{equation}
\end{cor}
\begin{proof}
In \eqref{expansion} take $x=3y$, $\epsilon_p=-1$,
$\epsilon_q=1$. The empty term vanishes since
$\mathcal T_p=\mathcal T_q=\mathcal T_{-1}$ on $A_8$.
Both singleton terms vanish by the evenness of $R_{\{l\}}$
as a function of $x$ and $(q/p)=-(p/q)=-1$. Thus
$4(1-c)E_\epsilon(3y)=R_3$. In \eqref{c4} and \eqref{c8}
the two signs are negative, giving
$(1-c)E_\epsilon(3y)=z_{-4pq}-z_{-8pq}$.
Now apply Lemmas~\ref{center} and \ref{ell} and restore the
$\sqrt{\pi}$ factors.
\end{proof}

\subsection{Three discriminants}
Use $p,q,r$ as in Theorem~\ref{C}. In this subsection write
\[
 D_1=-8pq,\qquad D_2=-4pqr,\qquad D_3=-8pqr,\qquad h_j=h_{D_j}.
\]
Thus $D_1$ here is the fixed $D_0$ in Theorem~\ref{C}.
Reciprocity gives
\begin{equation}\label{signs}
 (q/p)=-1,\quad (p/q)=1,\quad
 (p/r)=(r/p)=1,\quad(q/r)=(r/q)=-1.
\end{equation}

\begin{lem}\label{tripleclass}
The numbers $u_1=h_1/8$, $u_2=h_2/16$, $u_3=h_3/16$
are integers.
\end{lem}
\begin{proof}
In each field the norm characters at the odd ramified primes
are jointly onto by Lemma~\ref{genus}. The following table gives
an order-two class in their common kernel. We list the signs of
the indicated prime ideal before multiplying by any further factor.
\[
\begin{array}{c|c|ccc|c}
 D &\text{prime ideal}&\nu_p&\nu_q&\nu_r&\text{ideal in the kernel}\\ \hline
 -8pq   &\mathfrak p_p&+&+&\text{--}&\mathfrak p_p\\
 -4pqr  &\mathfrak p_q&-&-&-&\mathfrak p_2\mathfrak p_q\\
 -8pqr  &\mathfrak p_p&+&+&+&\mathfrak p_p
\end{array}
\]
Away from the indicated prime these are \eqref{signs}.
At the prime itself use the principal product of
Lemma~\ref{genus}(1). For example in the first row
$\nu_p(\mathfrak p_p)=(2/p)(q/p)=1$. In the middle row
$\nu_q(\mathfrak p_q)=(p/q)(r/q)=-1$ and all three signs of
$\mathfrak p_2$ are negative. In the last row the extra factor
$(r/p)$ is positive.
The norms $p,2q,p$ in the three rows are not represented by
$x^2+2pqy^2$, $x^2+pqry^2$, $x^2+2pqry^2$, respectively.
The ideals are therefore nonprincipal and have principal squares.
The extra factor two in each kernel proves the claim.
\end{proof}

\begin{lem}\label{tripleformula}
Let $P=\{p,q,r\}$ and take every $\epsilon_l=1$. Then
\begin{equation}\label{vectortriple}
         (1-c)E_\epsilon(y)=z_{D_3}-z_{D_2}-z_{D_1}\quad
                         \text{in }U_{8pqr}.
\end{equation}
In particular, without \eqref{rank},
\begin{equation}\label{producttriple}
 \frac{\Omega_{D_3}^{u_3}}
      {\Omega_{D_2}^{u_2}\Omega_{D_1}^{u_1}}
 \smod
 \Gamma(1/2)^{u_3-u_2-u_1-|I_\epsilon|}
 \prod_{a\in I_\epsilon}
     \Gamma\left(\left\{\frac18+\sum_{l\in P}\frac{a_l}{l}\right\}\right).
\end{equation}
\end{lem}
\begin{proof}
We evaluate \eqref{expansion}. On $A_8$ the three substitutions
are $A,A,\mathcal T_{-1}A$. The operator for $S=\varnothing$
on $R_\varnothing$ is $(1+A)^2(1-A)$.
For the singleton supports $p,q,r$ the operators, before the
overall minus sign, are respectively
$(1-A)(1+A)$, $(1+A)(1-A)$, $(1+A)(1-A)$ by \eqref{signs}.
All these contributions vanish. For the three two-element supports
the operator is $1+A$. For $pr$ and $qr$ the character is odd
and its value at two is $1$. Hence \eqref{odd} makes both zero.
Writing $pq$ for the support $\{p,q\}$, we obtain
\[
      8(1-c)E_\epsilon(y)=(1+A)R_{pq}(y)-R_P(y).
\]
For $pq$ the sign $\kappa_{\{p,q\}}$ in Lemma~\ref{crt} is $-1$
and $pq\equiv1\bmod8$. For $P$ that sign is also $-1$,
$pqr\equiv5\bmod8$, and $\lambda_P(2)=-1$. Hence
\[
 C_{D_1}=-(1+A)R_{pq}(y),\qquad
 C_{D_2}=(1-A)R_P(y),\qquad C_{D_3}=-(1+A)R_P(y).
\]
Divide by eight and use the normalizations in \eqref{data}.
This gives \eqref{vectortriple}. The centered Gamma map and
\eqref{cs} give \eqref{producttriple}. The arguments in both
\eqref{pairidentity} and \eqref{producttriple} have primary
component at two of order eight, so none is integral.
\end{proof}

\subsection{Independence of the surviving classes}
The relation \eqref{vectortriple} alone does not determine the joint
degree. The following test distinguishes the classes it involves.

\begin{lem}\label{binary}
The class of $z_{-4pqr}$ in $H_{4pqr}$ does not belong to the
image of $H_{4pq}$.
\end{lem}
\begin{proof}
We construct a $c$-invariant functional $L:U_{4pqr}\to\F$.
Use additive coordinates
\[
       x=i/4+a/p+b/q+t/r
\]
with the four numerators taken modulo the respective denominators.
In $\F$ put
\[
 f(t)=\one_{t=1}+\one_{t=-1},\qquad
 h(t)=\one_{t=1}+\one_{t=q^{-1}\bmod r}.
\]
Give $[x]$ value zero if $i$ is even or $a=0$ or $t=0$.
Otherwise set
\begin{equation}\label{binarytest}
 L([x])=
 \begin{cases}
 f(t), & b=0,\\
 \one_{b=1}h(t)+\one_{b=-1}h(-t), & b\ne0 .
 \end{cases}
\end{equation}
This rule is invariant under simultaneous negation.
For the distribution relations at two, the two lifts have the
same parity of $i$ and equal values, and the target has even $i$.
At $p$ there are $p-1$ equal contributions and one zero.
At $r$ the sums of $f,h$ and $h(-\,\cdot\,)$ all vanish.
At $q$ sum over the $q$ shifts of a point with $b=0$. When
$i$ is odd and $a,t$ are nonzero the sum is
$f(t)+h(t)+h(-t)=f(qt)$, the value on multiplying by $q$.
In the other cases both sides vanish. This verifies \eqref{dist}
at all four primes.

The functional kills $(1-c)U_{4pqr}$ and all symbols from $U_{4pq}$.
We compute its value on $z_{-4pqr}$ by \eqref{positive}.
For a component $l^e$ write $B_{l^e}$ for the sum of the local
symbols on which the local character is positive. A local positive
set in \emph{numerator} coordinates can become the negative set in
additive coordinates. More directly, expand the product in additive
coordinates using $B_{l^e}=(T_{l^e}+C_{\{l\}})/2$ on free symbols.
This gives
\begin{equation}\label{additive}
              B_4 B_p B_q B_r
          = \pm z_{-4pqr}+\sum_{\varnothing\ne S\subsetneq\{2,p,q,r\}}
                                     n_S z_S,\qquad n_S\in\Z .
\end{equation}
Indeed each missing prime contributes, by \eqref{norm}, the factor
$\chi_S(l^e)-\chi_S(l^{e-1})$ on the retained character sum,
which is zero or $\pm2$. The retained sum differs from $C_S$ by
a fixed sign from the change of coordinates. The empty term vanishes.
The same expansion holds at every sublevel. Here the index $2$
stands for the full component of order four.

Only $S=\{2,p,r\}$ can contribute among the proper supports
of \eqref{additive}. On this support apply the same expansion to
$B_4 B_p B_r$. All smaller terms vanish under $L$, and the two
points $t=\pm1$ both have positive character at $r$. Hence
$L(z_S)=0$. On the full positive product the coordinate at four
has one choice, and $a$ has $(p-1)/2$ choices, an odd number.
Exactly one of $b=\pm1$ is positive at $q$, namely $1$. Finally
$1$ is positive and $q^{-1}$ is negative at $r$ by \eqref{signs}.
Thus $L(B_4B_pB_qB_r)=1$, proving the lemma.
\end{proof}

\begin{proof}[Proof of Theorem~\ref{C}]
For the chosen primes $r$ put $M=8pq\prod_r r$ and identify
$H_{M/2}$ with $H_M$. By Lemma~\ref{tripleclass} all $b_D$ equal
one. Let $X=\cl{z_{-8pq}}$ and $Y_r=\cl{z_{-4pqr}}$ in $H_M$.
The class $X$ is nonzero by Lemma~\ref{top} and comes from
$H_{4pq}$. By Lemma~\ref{binary} and Proposition~\ref{kub}(3),
each $Y_r$ has a nonzero coordinate indexed by a subset containing
$r$. All other $Y_{r'}$ and $X$ vanish at that coordinate.
Consequently $X$ and all $Y_r$ are independent.
By \eqref{vectortriple} the classes of the full list are precisely
\[
                         X,\qquad Y_r,\qquad X+Y_r .
\]
They are nonzero and pairwise distinct. Their rank is $k_0+1$.
Apply Theorem~\ref{A} to the pairs and to the full list.
\end{proof}

\section{Examples and finite checks}\label{sec:checks}
All computations needed for the examples use integers. The arguments
for the families above do not depend on the examples.
The exact degrees and intersection statements here use \eqref{rank}.
The class numbers and product formulas do not.

\begin{ex}[A quadratic field inside a quartic field]
Take $p=23,q=7$ in Corollary~\ref{pairformula}. Then
$h_{-644}=16$ and $h_{-1288}=8$.
Theorem~\ref{B} gives degrees four and two, with
$K_{-1288}$ the unique quadratic subfield of $K_{-644}$ over $\B$.
The explicit inclusion reads
\[
  \frac{\Omega_{-1288}}{\Omega_{-644}^2}\smod
  \frac{\Gamma(1/2)^{43}}
   {\displaystyle\prod_{a\in N_{23},\,b\in N_7^+}
             \Gamma(\{3/8+a/23+b/7\})}.
\]
Here $|N_{23}||N_7^+|=44$.
\end{ex}

\begin{ex}[Three quadratic subfields of a biquadratic field]
For $p=3,q=11,r=13$ the three class numbers for $D_1=-264$,
$D_2=-1716$ and $D_3=-3432$ are $8,16,16$.
The three individual degrees are two. The compositum is biquadratic
and these are its three quadratic subfields.
With $I=N_3^+\times N_{11}^+\times N_{13}^+$, \eqref{producttriple}
becomes
\[
 \frac{\Omega_{-3432}}{\Omega_{-264}\Omega_{-1716}}
 \smod \frac{\displaystyle
 \prod_{(a,b,t)\in I}\Gamma(\{1/8+a/3+b/11+t/13\})}
 {\Gamma(1/2)^{85}} .
\]
The numerator has $2\cdot6\cdot7=84$ factors.
\end{ex}

For reproducibility, the following finite prescription suffices to
verify the class numbers and the two products. For each $d=-D$
above one may count primitive reduced positive forms by taking
$1\le A\le\lfloor\sqrt{d/3}\rfloor$, $-A\le B\le A$,
$C=(B^2+d)/(4A)$ integral, $C\ge A$, $\gcd(A,B,C)=1$, with
$B\ge0$ if $|B|=A$ or $A=C$. The equivalent character sum is
$h_D=-\sum_{a\in G_d}a\chi_D(a)/d$ for $D<-4$.
For the first product take $m=1288$ and for the second take
$m=3432$. Replace each $\Gamma(a/m)$ by $(-ua\bmod m)$ in
$[0,m-1]$, each $\Omega_D$ by $m(1+\chi_D(u))/2$, and products
and powers by sums and scalar multiples. The latter substitution
follows from \eqref{cs} and the character sum.
The resulting equalities hold at all $528$ and $960$ units $u$,
respectively. In fact the sign of the Gamma products was fixed
in the distribution identities before taking these numerical checks.

\medskip
\noindent\textit{Use of AI.}
OpenAI's Codex assisted substantially with the mathematical
derivations, literature searches, computational checks and drafting
of this paper. The external results used in the proofs are identified
separately in the text.

\end{document}